\documentclass[12pt,reqno]{article}

\usepackage[usenames]{color}
\usepackage{amssymb}
\usepackage{graphicx}
\usepackage{amscd}
\usepackage[colorlinks=true,
linkcolor=webgreen,
filecolor=webbrown,
citecolor=webgreen]{hyperref}

\definecolor{webgreen}{rgb}{0,.5,0}
\definecolor{webbrown}{rgb}{.6,0,0}

\usepackage{color}
\usepackage{fullpage}
\usepackage{float}

\usepackage{graphics,amsmath,amssymb}
\usepackage{amsthm}
\usepackage{amsfonts}
\usepackage{latexsym}

\begin{document}

\vspace*{2.1cm}%2.1cm

\theoremstyle{plain}
\newtheorem{theorem}{Theorem}
\newtheorem{corollary}[theorem]{Corollary}
\newtheorem{lemma}[theorem]{Lemma}
\newtheorem{proposition}[theorem]{Proposition}
\newtheorem{obs}[theorem]{Observation}
\newtheorem{claim}[theorem]{Claim}

\theoremstyle{definition}
\newtheorem{definition}[theorem]{Definition}
\newtheorem{example}[theorem]{Example}
\newtheorem{remark}[theorem]{Remark}
\newtheorem{conjecture}[theorem]{Conjecture}
\newtheorem{question}[theorem]{Question}

\begin{center}

\vskip 1cm

{\Large\bf Quaternary Hamilton cycles in even Kneser graphs} %

\vskip 5mm 
\large
Italo J. Dejter

University of Puerto Rico

Rio Piedras, PR 00936-8377

\href{mailto:italo.dejter@gmail.com}{\tt italo.dejter@gmail.com}
\end{center}

\begin{abstract}
J. R. Johnson's inductive construction of Hamilton cycles in sparse Kneser graphs not including the odd graphs 
 is reinterpreted via a quaternary notation and developed explicitly and graphically for initial basic different situations of even Kneser graphs.
\end{abstract}

\section{Introduction}

J. R. Johnson's 2011 inductive construction \cite{RJ} of Hamilton cycles in many Kneser graphs, distinguished here as {\it even Kneser graphs}, and are combined with the M\"utze-Nummenpalo-Walczak's 2021 construction of Hamilton cycles in odd graphs with the exception of the Petersen graph \cite{Hcs}, motivates us to introduce a quaternary alphabetical notation in order to approach and reinterpret their assemblage. Such quaternary approach is applied in order to interpret explicit cases of  Hamilton cycles in those even Kneser graphs. 
In our final sections, the said examples are devised so as to indicate concretely the patterns that compose the technical details of the intervening quaternary assemblage. 

We will first mention the main results from \cite{RJ}, then combine them with those from \cite{Hcs}. Our above mentioned quaternary notation is given in Section~\ref{nota}. By means of it, the construction in \cite{RJ} is reinterpreted in Section~\ref{cons}, with the sustaining lemmas and remaining proofs in Section~\ref{resto}. Our examples are then developed in Sections~\ref{exa}--\ref{ejemplo6}..

Let $\Sigma=\{1,\ldots,n\}$ and $3\le r=\frac{n-z}{2}\in\mathbb{Z}$, ($0<z\equiv n\equiv 0\mod 2$). The {\it Kneser graph} $K(n,r)=K(\Sigma,r)=(V,E)$ is the graph with
$V=\Sigma^{(r)}=\{\xi\subseteq\Sigma:|\xi|=r\}$, where two vertices $\xi,\eta$ are adjacent if $\xi\cap\eta=\emptyset$. 
If $3\le r=\frac{n-z}{2}\in\mathbb{Z}$, with $0<z\equiv n\equiv 0\mod 2$, then $K(n,r)$ will be said to be an {\it even Kneser graph}. Thus, the characteristic vectors of the vertices of even Kneser graphs are even-length tuples formed by an even number of 0s and an even number of 1s, with at least two more 0s than 1s. Then, those binary entries (0s and 1s) are to be partitioned into pairs of contiguous entries to which we will assign quaternary numbers 0, 1, 2, 3 as in display (\ref{4}). 
The following theorem and corollary are due to \cite{RJ}.

\begin{theorem}\label{t1}
Let $3\le r=\frac{n-z}{2}\in\mathbb{Z}$, with $0<z\equiv n\equiv 0\mod 2$. If $K(2a+\frac{z}{2},a)$ has either a Hamilton cycle or an isomorphism onto the Petersen graph $K(5,2)$, for each $1\le a\le\lfloor \frac{r}{2}\rfloor$, then the even Kneser graph $K(n,r)$ has a Hamilton cycle.
\end{theorem}

\begin{corollary}\label{c2}
If $K(2r+\frac{z}{2},r)=K(2r+1,r)$ has a Hamilton cycle for each $r$ such that $3\le r\le k$, then the even Kneser graph $K(2r+z,r)=K(2r+2,r)$ has a Hamilton cycle for each $r$ such that $3\le r\le 2k+1$.
\end{corollary}

Later on, in 2021, \cite{Hcs} provided a proof of the following result.

\begin{theorem}\label{mutze}
If $3\le r\in\mathbb{Z} $, then $K(2r+1,r)$ is hamiltonian.\end{theorem}

An interpretation of Theorem~\ref{mutze} via a natural coloring of the arcs of $O_r$ was given in 2023 \cite{odd}.
Combining Theorem~\ref{mutze} with Corollary~\ref{c2} yields the following theorem \cite{Hcs}.

\begin{theorem}\label{espoco}
If $3\le r\in\mathbb{Z}$ and $0\le a\in\mathbb{Z}$, then the even Kneser graph $K(2r+2^a,r)$ is hamiltonian.
\end{theorem}

Theorem~\ref{espoco} was mentioned by Merino, M\"utze and Namrata \cite{MMN} in proving that every Kneser graph $K(n,r)$ is hamiltonian, for $r\ge 1$ and $n\ge 2r+1$, just in passing ahead with the remaining larger cases, that employ ``gliders" reminiscent of J. H. Conway's Game of Life. 
However, the results of \cite{RJ} are mentioned briefly in such a proof of \cite{MMN}, while, as said above, we think that the proofs of \cite{RJ} still needs to be clarified.  To this end, let $n=2m$. Since $n=2r+z$, then $m=r+\frac{z}{2}$. Then, the six examples provided in Sections~\ref{exa}--\ref{ejemplo6}, below, are for parameter pairs $(n,r)=(8,3),(10,3),(10,4),(12,4),(12,5),(14,6)$, covering a case each of the different essential situations.% created by our reinterpretation of the results of \cite{RJ}.

\section{Quaternary alphabetical notation}\label{nota}
 
If $a$ and $b$ are positive integers, let $[a,b]=\{a,a+1,\ldots,b-1,b\}$.

Let $n=2m\equiv 0\mod 2$. Let $p_i=\{2i-1,2i\}$, for $1\le i\le m$. Then, the pairs $p_1,\ldots,p_m$ partition $[1,n]$. If $\xi$ is a subset of $[1,n]$, let us define the index $\xi(i)$ as in display (\ref{4}). 
\begin{eqnarray}\label{4}\xi(i)=\begin{cases}
0,&\mbox{if }\xi\cap p_i=\emptyset; \\
1,&\mbox{if }\xi\cap p_i=\{2i-1\};\\
2,&\mbox{if }\xi\cap p_i=\{2i\};\\
3,&\mbox{if }\xi\cap p_i=p_i.
\end{cases}
\end{eqnarray}
Let the subset $\xi$ of $[1,m]$ be represented by the $m$-tuple $(\xi(1),\xi(2),\ldots,\xi(m))\in\mathbb{Z}_4^m=\{0,1,2,3\}^m$, where the symbols 0, 1, 2, 3 represent the integer (mod 4) readings of the binary strings 00, 01, 10 11 of $\mathbb{Z}_2^2$, that is the supports of the four successive cases of $\xi(i)$ in terms of $\xi$ and the pairs $p_i$. 

By denoting $\overline{c}=3-c$, for $c=1$ or $c=2$, we set $\alpha(\xi)$, $\beta(\xi0$ and $\phi_\xi$ as in display (\ref{ABf}).
\begin{eqnarray}\label{ABf}\begin{array}{l}\alpha(\xi)=\{i\in[1,m]:\xi(i)=3\},\\
\beta(\xi)=\{i\in[1,m]:\xi(i)\in\{1,2\}\}\mbox{ and}\\
\phi_\xi:\beta(\xi)\rightarrow \{1,2\}\mid \phi_\xi(i)=\overline{\xi(i)},\forall i\in[1,m].\end{array}\end{eqnarray} 

Notice that 
\begin{enumerate}\item $\alpha(\xi)\cap \beta(\xi)=\emptyset$; \item $|\xi|=2|\alpha(\xi)|+|\beta(\xi)|$;
\item $(\alpha(\xi),\beta(\xi),\phi_\xi)$  represents the subset $\xi$ of $[1,m]$.\end{enumerate}
Both representations of a set $\xi$, by means of the $\xi(i)$ and by means of the triple $(\alpha(\xi),\beta(\xi),\phi_\xi)$ are to be used indistinctly.

If $a$ and $b$ are in $[0,m]$, let $\Sigma_{a,b}$ be the collection of subsets $\xi$ of $[1,m]$ given by $\{\xi\subseteq[1,n]:|\alpha(\xi)|=a,|\beta(\xi)|=b\}$. It can be seen that: $[1,n]^{(r)}=\cup_{a=0}^{\lfloor\frac{r}{2}\rfloor}(\Sigma_{a,r-2a}),$ as a disjoint union yielding a splitting of $[1,n]^r$. 

Let {\bf(a)} $K_a(n,r)$ be the subgraph of $K(n,r)$ induced by the collection of subsets $\Sigma_{a,r-2a}$, where $1\le a\le m$; {\bf(b)} $K_A(n,r)$  be the subgraph of $K(n,r)$ induced by a disjoint union $\cup_{a\in A}(\Sigma_{a,r-2a})$, where $A\subset[1,m]$.

Let $\tau$ be a permutation of $[1,n]$. Then $\tau$ yields a homomorphism $\tau'\in Aut(K(n,r))$, the group of automorphisms of $K(n,r)$. If the permutation $\tau$ of $[1,n]$  maintains the splitting of $[1,n]$ into pairs $p_1,\ldots,p_m$, then $\tau'$ maintains the sets $\Sigma_{a,r-2a}$. Permuting or reordering the pairs $p_1,\ldots,p_r$, will be understood as applying such automorphisms $\tau'$. 

\section{Constructions}\label{cons}

We take $n=2m\equiv 0\mod 2$. The plan is to revise cycles in each $K_a (n,r)$ and then to connect those cycles. In the beginning, a Hamilton cycle $H_0$ for $K_0(n,r)$ is created. 
If $c\in\{1,2\}^k$. then $3^k-c$ will be referred as $\overline{c}$, where substraction is taken in $\mathbb{Z}_4^k$ and notation $3^x=\underbrace{3,\ldots,3}_x$ is used, ($x\in\mathbb{Z}$). We also use notation $0^x=\underbrace{0,\ldots,0}_x$.

\begin{lemma}\label{l1}
For $n\ge 2r+2\equiv 0\mod 2$, where $r\ge 3$, a Hamilton cycle $H$ of $K_0(n,r)$ exists with every $c\in\{1,2\}^{r-2}$ yielding an edge $\xi\eta$ of $H$, with
$\xi=(c,0,\frac{3\pm 1}{2},\frac{3\pm 1}{2},0^{m-r-1})$ and
$\eta=(\overline{c},\frac{3\pm 1}{2},0,\frac{3\pm 1}{2},0^{m-r-1}).$
\end{lemma}

\begin{lemma}\label{l2}
If $K(2a+m-r,a)$ is either hamiltonian or isomorphic to the Petersen graph $K(5,2)$, where $m=\frac{n}{2}$ and $a\in[1,\lfloor\frac{r}{2}\rfloor]$ with $a\ne 2$ whenever $(n,r)=(10,4)$, then  $K_a(n,r)$ has a cycle splitting $\mathcal{C}=\{C_1,C_2,\ldots,C_k\}$, where $k\le 2^{r-2a}$. Moreover, such splitting can be taken such that
\begin{enumerate}
\item for $i\in[1,k]$, each $C_i\in\mathcal{C}$ contains  an edge $\xi\eta$ with 
$\xi=(c(i),3^a,0^a,0^{m-r})$ and $\eta=(\overline{c(i)},0^a,3^a,0^{m-r})$,
 where $c(1),c(2),\ldots,c(k)$ are distinct elements of $\{1,2\}^{r-2a}$;
\item there is a permutation $\pi$ of $\{p_1,\dots,p_m\}$ so that $\forall d\in\{1,2\}^{r-2a-2}$ an edge $\xi\eta$ exists in some $C_i\in\mathcal{C}$ with $\xi=(d,0,0^a,\frac{3\pm 1}{2},3^a,\frac{3\pm 1}{2},0^{m-r-1})$, $\eta=(\overline{d},\frac{3\pm 1}{2},3^a,0,0^a,\frac{3\pm 1}{2},0^{m-r-1})$.
\end{enumerate}
\end{lemma}

Lemmas~\ref{l1} and~\ref{l2} are proved in Section~\ref{resto}, where connecting a cycle into another cycle is a  procedure used repeatedly. Specifically, 
suppose that in a graph $G$ we have two vertex-disjoint cycles
$C=x_1,x_2,\ldots x_k$ and $D=y_1,y_2,\ldots,y_\ell$. If for some $1\le i\le k$ and $1\le j\le\ell$ there are edges $x_iy_j$ and $x_{i+1}y_{j+1}\in E(G)$, then \cite{RJ} notes that a new cycle 
$$x_1x_2,\ldots,x_{i-1},x_i,y_j,y_{j-1},\ldots,y_1,y_\ell,\ldots,y_{j+1},x_{i+1},x_{i+2},\ldots,x_k$$
is formed by attaching such edges while eliminating the edges of the form $x_ix_{i+1}$ and also $y_jy_{j+1}$. 
Such construction is referred to as {\it connecting a cycle $D$ into a cycle $C$}, so we say that we {\it connect $D$ into $C$}.
Various cycles can be connected into $C$, if the deleted edges of $C$ for connecting each cycle to take place are different.

\begin{proof} {\it (Theorem~\ref{t1})}. Among others, Hamilton cycles in $K(8,3)$, $K(10,3)$ and $K(10,4)$ are given in Figures~\ref{fig1}, \ref{fig2} and~\ref{fig3}, respectively, in accordance with assemblage instructions given in Sections~\ref{resto} in relation with the proofs of Lemma~\ref{l1} and~\ref{l2}. 
Take $(n,r)\ne(10,4)$. By induction on $i$, it will be shown that a cycle covering $V(K_{\{0,\ldots,i\}}(n,r))$ is obtained passing, $\forall d\in\{1,2\}^{r-2i-2}$, through an edge $\xi\eta$, where 
$\xi=(d,0,0^i,\frac{3\pm 1}{2},3^i,\frac{3\pm 1}{2},0^{m-r-1})$ and
$\eta=(\overline{d},\frac{3\pm 1}{2},3^i,0,0^i,\frac{3\pm 1}{2},0^{m-r-1}).$ 
For $i=\lfloor \frac{r}{2}\rfloor$, this produces a Hamilton cycle in $K(n,r)$, which proves Theorem~\ref{t1} in  this case, with 
Lemma~\ref{l1} insuring that this is true for $i=0$.

Let us assume that the statement of Theorem~\ref{t1} holds for $a=i$ such that $0\le i\le\lfloor\frac{r}{2}\rfloor$. Let $H_i$ be a Hamilton cycle in $K_{\{0,1,\ldots,i\}}(n,r)$. 
By taking $a=i+1$, Lemma~\ref{l2} insures the existence of a decomposition $\mathcal{C}=\{C_1,C_2,\ldots,C_t\}$ of $K_{i+1}(n,r)$ into cycles. The constrains of such lemma are met, since $\frac{z}{2}=m-r$, and by its item 1, each $C_i$ has an edge $\xi\eta$ with endvertices
$$\begin{array}{l}
\xi=(c,3^{i+1},0^{i+1},0^{m-r}),\\
\eta=(\overline{c},0^{i+1},3^{i+1},0^{m-r}),
\end{array}$$
for some $c\in\{1,2\}^{r-2i-2}$, with distinct $c(1),\ldots,c(t)$ in place of $c$ in $C_1,\ldots,C_t$, respectively.

By induction, for each $d\in\{1,2\}^{r-2i-2}$, there is an edge $\xi\eta$ in $H_i$ with endvertices
$$\begin{array}{l}
\xi=(d,0,0^i,\frac{3\pm 1}{2},3^i,\pm 1,0^{m-r-1}),\\
\eta=(\overline{d},\frac{3\pm 1}{2},3^i,0,0^i,\frac{3\pm 1}{2},0^{m-r-1}).
\end{array}$$
For each $c(j)$ as above, an edge $\xi\eta$ such that $d=\overline{c(j)}$ can be found. 

The edges $\xi\eta$ obtained in such a way are then employed to connect each of the cycles $C_1,\ldots,C_t$ into $H_i$. 
This produces a cycle $H'_{i+1}$ covering $V(K_{\{0,1,\ldots,i+1\}}(n,r))$. 

At this point, a permutation $\pi$ of the pairs $p_1,\ldots,p_m$ is considered with the properties of item 2 of Lemma~\ref{l2}. Then, application of such $\pi$ is performed to each vertex of $H'_{i+1}$. But $H'_{i+1}$ is mapped by $\pi$ onto another cycle $H_{i+1}$ with all vertices of $K_{\{0,1,\ldots,i+1\}}(n,r)$. By Lemma~\ref{l2}, for each $d\in\{1,2\}^{r-2i-2}$ there is an edge $\xi\eta$ in one of the cycles $C_1,\ldots,C_t$ with

$$\begin{array}{l}
\xi=(d,0,0^{i+1},\frac{3\pm 1}{2},3^{i+1},\frac{3\pm 1}{2}, 0^{m-r-1}),\\
\eta=(\overline{d},\frac{3\pm 1}{2},3^{i+1},0,0^{i+1},\frac{3\pm 1}{2},0^{m-r-1}).
\end{array}$$
The edges $\xi\eta$ are not eliminated by connecting $C_1,\ldots,C_t$ into $H_i$. The only eliminated edges are of the form $\xi\eta$ with $\beta(\xi)=\beta(\eta)$. Then, $H_{i+1}$ meets the constrains of the theorem, so its proof is complete.
\end{proof} 

\section{Assemblage}\label{resto}

Let $1\le b\le m$ in $\mathbb{Z}$. Given a finite set $\Sigma$ with $|\Sigma|=m$, let $G(m,b)$ be the graph with vertex set $\Sigma^{(b)}$ and any two vertices $\alpha$ and $\beta$ adjacent if $|\alpha\cap\beta|=b-1$. Up to isomorphism, $G(\Sigma,b)$  depends only on the cardinality of $\Sigma$. Thus, we can denote $G(m,b)=G([1,m],b)$.

\begin{lemma}\label{l4}
For all $1\le b\le m$ in $\mathbb{Z}$, the graph $G(m,b)=G([1,m],b)$ contains
\begin{enumerate}
\item a Hamilton path $$([1,b],\ldots,[1,b-1]\cup\{b\},[1,b-1]\cup\{b+1\},\ldots\ldots,[1,b-1]\cup\{m\},\ldots,[m-b+1,m]),$$ 
\item a Hamilton cycle that includes the vertices 
$$[1,b-1]\cup\{b\},[1,b-1]\cup\{b+1\},\ldots\ldots,[1,b-1]\cup\{m\}$$ in consecutive order,
\end{enumerate}
where if $m=b$ then we take the vertex $[1,m]$ as being both a Hamilton path and a Hamilton cycle.
\end{lemma}

\begin{proof}
By induction on $m$. The statement clearly holds for $m=2$ by taking the edge $G(2,1)$ to be  a cycle. It can be assumed that for all $k\in\mathbb{Z}$ such that $1\le k\le m-b+1$, there exists a Hamilton path in $G([k+1,m],b-1)$ starting at $[k+1,k+b-1]$ and ending at $[m-b+2,m]$. Attaching $k$ to the set represented by each vertex (modifying it) gives a path $P_k$ in $G(m,b)$ from $[k,k+b-1]$ to $\{k\}\cup[m-b+2,m]$ containing all the vertices $v$ of $G(m,b)$ with $\min(v)=k$. Denote the reverse of a path $P$ by $P^{-1}$. Now, the path claimed by item 1 is given by $P_1;P_2^{-1};P_3;P_4^{-1};\ldots;P_{m-b+1}$, and the cycle claimed  by item 2 is given by $P_1^{-1};P_2;P_3^{-1};P_4;\ldots;P_{m-b+1}$, where $P_{m-b+1}$ is a single vertex in both claims and semicolons are used to indicate concatenations. 
\end{proof}

\begin{example}\label{arose} For $(m,b)=(6,3)$, the paths $P_i$, for $i=1,2,3,4$, arise from paths $G(m,b)$ with $m<6$ (enclosed between parentheses) as follows, where each vertex of $G(6,3)$ is written as a set of digits without separating commas or delimiting parentheses, but commas and semicolons are used for vertex continuations and concatenations, respectively 
$$\begin{array}{l}
P_1\!\!=\!123,126,125,124,134,136,135,145,146,156(G([1,\!5],\!2)\!:\!12,\!15,\!14,\!13;\!23,\!25,\!24;\!34,\!35;\!45)\\
P_2\!\!=\!234,235,236,246,245,256\hspace*{3.3cm}(G([1,\!4],\!2)\!:\!12,\!13,\!14;\!24,\!23;\!34)\\
P_3\!\!=\!345,346,356\hspace*{5.7cm}(G([1,\!3],\!2)\!:\!12,\!13,\!23)\\
P_4\!\!=\!456\hspace*{7.3cm}(G([1,\!4],\!2)\!:\!12)\\
\end{array}$$
and so we have the Hamilton path $P_1,P_2^{-1},P_3,P_4^{-1}=$
$$123,126,125,124,134,136,135,145,146,156;256,245,246,236,235,234;345,346,356;456$$ and the Hamilton cycle $(P_1^{-1},P_2,P_3^{-1},P_4)=$
$$(156,146,145,135,136,134,124,125,126,123;234,235,236,246,245,256;356,346,345,456).$$
\end{example}

Let $2<r<m$ and let $1\le a\le\lfloor\tfrac{r}{2}\rfloor$. To prove Lemmas~\ref{l1} and~\ref{l2}, let
\begin{eqnarray}\label{bst}b=r-2a,\; s=\tbinom{m}{b}\;\;\mbox{ and }\;t=\tbinom{m-b}{a}.\end{eqnarray}
Recalling the notation of display (\ref{ABf}), let $B=\beta_1,\ldots,\beta_s$ be an order of $b$-subsets of $[m]$, and $\forall i\in[1,s]$, let $A^{(i)}=\alpha_1^{(i)},\ldots,\alpha_t^{(i)}$ be an order of $a$-subsets 
of $[1,m]\setminus \beta_i$. We use these orders and a single function $\phi:\beta_1\rightarrow\{1,2\}\subset\mathbb{Z}_4$ to construct an order $P=\rho_1,\ldots,\rho_{st}$ of $r$-subsets of $[1,n]$. (In all our applications, $P$ will be a path in $K(n,r)$). We define the $r$-subsets $\rho_k$ of $[1,n]$ by specifying $\beta(\rho_k),\alpha(\rho_k)$ and $\phi_{\rho_k}$. 

The order $B$ needed in the proof of Lemma~\ref{l2} will be given as a Hamilton cycle $B=(\beta_1,\ldots,\beta_s)$ in $G(m,b)$. By Lemma~\ref{l4} (and relabeling elements of the ground set) we will have this cycle to have $\beta_1=[m-b+1,m]$ and $\beta_s=\{1\}\cup[m-b+2,m]$.

For each $k\in\mathbb{Z}$ such that $1\le k\le st$, we can find $x$ and $y$ such that $1\le x\le s$, $1\le y\le t$ and $k=(x-1)t+y$. We set 
\begin{eqnarray}\label{P}\beta(\rho_k)=\beta_x\,, \alpha(\rho_k)=\alpha_y\;\mbox{ and }\; \phi_{\rho_1}=\phi.\end{eqnarray} Assume $\phi_{\rho_{k-1}}$ is given and define $\phi_{\rho_k}$ inductively as follows.

If $\beta(\rho_k)\setminus \beta(\rho_{k-1})=\{r_1,\ldots,r_\ell\}$ and $\beta(\rho_{k-1})\setminus \beta(\rho_k)=\{s_1,\ldots,s_\ell\}$, with $r_1<r_2<\cdots <r_\ell$ and $s_1<s_2<\cdots <s_\ell$,
then 
\begin{eqnarray}\label{eqn}\phi_{\rho_k}(x)=\begin{cases}
\overline{\phi_{\rho_{k-1}}(x)},&\mbox{if }k\in \beta(\rho_k)\cap \beta(\rho_{k-1});\\
\phi_{\rho_{k-1}}(s_i),&\mbox{if }x=r_i.
\end{cases}\end{eqnarray}
Note that if $\beta(\rho_k)=\beta(\rho_{k-1})$, then $\phi_{\rho_k}=\overline{\phi_{\rho_{k-1}}}$. 
 The order $P$ is expressed as $$P(B;\phi;A^{(1)},\ldots,A^{(s)})$$ and we refer to this as {\it the $P$ assembly}.
  
 Notice that $\phi$ is reversible: if $\beta(\rho_{k-1})$, $\beta(\rho_k)$ and the functions $\phi_{\rho_k}$ are known, then $\phi_{\rho_{k-1}}$ is solely established by (\ref{eqn}).
  
This assembly is employed to assemble paths in $K(n,r)$. We need to know when consecutive sets in the orders $P$ are disjoint. For that, the following lemma is used.
  
\begin{lemma}\label{l3}
If $B$, $\phi$ and $A^{(i)}$ are as above and 
\begin{enumerate}
\item[(a)] $\alpha_1^{(i)}\cap \beta_{i-1}$ is empty, $\forall i$ such that $2\le i\le s$,
\item[(b)] $\alpha_t^{(i)}\cap \beta_{i+1}$ is empty, $\forall i$ such that $1\le i\le s-1$,
\item[(c)] each $A^{(i)}\subset K([1,m]\setminus \beta_i\,,\,a)$ is a path, ($\alpha_k^{(i)}\cap \alpha_{k+1}^{(i)}=\emptyset$, $\forall 1\le i\le s$; $\forall 1\le k\le t-1$), 
\item[(d)] $\alpha_t^i)\cap\alpha_1^{i+1}=\emptyset$,
\end{enumerate} 
then $P(B;\phi;A^{(1)},\ldots,A^{(s)})$ is a path in $K(n,r)$.
\end{lemma}

\begin{proof}
Let $\xi,\eta$ be subsets of $K(n,r)$. Then, $\xi\cap \eta=\emptyset$ except if one of the following items is true for an index $i$, for which $\xi,\eta$ are interpreted as is $\xi$ in display (\ref{4}):
\begin{enumerate}
\item $(\xi(i),\eta(i))\in\{(\frac{3\pm 1}{2},3),(3,\frac{3\pm 1}{2})\}$,
\item $(\xi(i),\eta(i))=(3,3)$,
\item $(\xi(i),\eta(i))\in\{(1,1),(2,2)\}$. 
\end{enumerate}
Case 1 does not hold because of (a) and (b).  
Case 2 does not hold because of (c) and (d), (where case (d) is missing in the statement of Lemma 3 \cite{RJ} but is actually taken into account here; see Example~\ref{missing}, below). Case 3 does not occur due to the definition of $\phi$.
\end{proof}

\begin{example}\label{missing} Here is a counterexample to Lemma 3 \cite{RJ} from which Lemma~\ref{l3} arises but misses condition (d) in Lemma~\ref{l3}.
Let $(m,r,a,b)=(4,3,1,1)$ and let $B=(4,2,3,1)$ with local orders $(2,3,1)$, $(1,3,4)$, $(1,2,4)$ and $(2,3,4)$. Then, conditions (a)-(c) hold for such values. However, both vertices at the first joint  contain $p_1$. This is overcome by adding condition (d), too, to the statement of Lemma 3 \cite{RJ}. 
\end{example}

\begin{proof} {\it (Lemma~\ref{l2})}.
Recall from display (\ref{bst}) that we take $b=r-2a$, $s={m\choose b}$ and $t={m-b\choose a}$. We employ the $P$ assembly to get $2^b$ paths in $K(n,r)$, each with $st$ vertices. 

For each $\beta_i$ fixed as the set of positions of an $m$-tuple filled with values of $\{1,2\}$, we define sets $\Phi_i$ and $\Psi_i$ of ``first" and ``last", respectively, remaining positions with value 3, for $1\le i\le s$ (setting successive subpaths connected into a cycle of $K_a$) inductively as follows:
\begin{enumerate}
\item For $i=1$, set $\Phi_1=[2,2+a-1]$; then $\Phi_1$ for $i>1$ is forced, by iteration of 2--3, below;
\item given $\Phi_i$\,, let $\Psi_i$ be the lexicographically least element (LLE) of $[1,m]^{(a)}$ with 
$\Psi_i\cap(\Phi_i\cup \beta_i\cup \beta_{i+1})=\emptyset$\,; 
(such a set exists, since $m-|\Phi_i\cup \beta_i\cup \beta_{i+1}|\ge m-(a+b-1)\ge r+1-(r-a+1)=a$);
\item given $\Psi_i$\,, we take $\Phi_{i+1}$ to be the LLE of $[1,m]^{(a)}$ with $\Phi_{i+1}\cap(\Psi_i\cup \beta_i\cup \beta_{i+1})=\emptyset$.
\end{enumerate}

Let us see that $\Psi_s=[b,b+a-1]$: Note that $t\in[b,b+a-1]\Rightarrow t\in \beta_{s-m+t}$. Since $t\notin \beta_x$, for $x>s-m+t$, then by construction, $t\notin \Phi_{s-m+t+1}$. But $\Psi_x$ is selected to be the LLE. Then $t\in \Psi_{s+m+t+1}$. 
In the same way, whenever $s-m+t\le x\le s$, then $t\notin \Phi_x$ and $t\in \Psi_x$. This implies $\Psi_s=[b,b+a-1]$.

Notice that $\Phi_1\cap(\Psi_s\cup \beta_s\cup \beta_1)=\emptyset$ (since $b+a-1<m-a-1$). Thus, a cycle is obtained by connecting $\beta_s$ to $\beta_1$ via consideration of the first position $\Phi_i$ and last position $\Psi_i$ for each subpath with $\beta_i$ fixed, where $1\le i\le s$.

Assuming $(m-b,a)\notin(5,2)$, a Hamilton cycle $A^{(i)}=\alpha_1^{(i)},\ldots,\alpha_t^{(i)}$ in $K([1,m]\setminus \beta_i,a)$ exists with $\alpha_1^{(i)}=\Phi_i$ and $\alpha_t^{(i)}=\Psi_i$ because of the constrains of this Lemma~\ref{l2}. Indeed $K([1,m]\setminus \beta_i,a)$ is $K(\frac{n}{2}-b,\frac{r-b}{2})$ for some $0\le b\le r-2$ or equivalently $K(r-b+\frac{n-2r}{2},\frac{r-b}{2})$ for some $\lfloor\frac{r}{2}\rfloor\ge\frac{r-b}{2}\ge 1$.

For each of the $2^b$ functions $\phi:\beta_1\rightarrow\{1,2\}\subset\mathbb{Z}_4$ there is a path $P(B;\phi;A^{(1)},\ldots,A^{(s)})=\rho_1,\ldots,\rho_{st}$ in $K_a(n,r)$, because of Lemma~\ref{l3}. Each selection of $\phi$ yields a different path. Since each such $\phi$ is reversible in the $P$ assembly, those $2^b$ paths split $K_a(n,r)$. There is a one-to-one correspondence from the set of terminal vertices of those paths to the set of their starting vertices by assigning $(\alpha(\rho_{st}),\beta(\rho_{st}),\phi)$ to  $(\alpha(\rho_1),\beta(\rho_1),g)$, where 
$g(x)=\overline{\phi(x)}$, if $x\in \xi_{st}\cap \xi_1$, and 
$g(x)=\phi(b-1)$, %xxxx 
if $x=m-1$. (Since $P_1=P_{st}\setminus\{b-1\}\cup\{m-1\}$, this is the same procedure used to construct  the $\phi_\xi$ in the $P$ assembly).
This yields the paths to be connected so as to constitute at most $2^{r-2a}$ cycles $C_1,\ldots,C_k$ covering $K(n,r)$.

An ordering of $p_1,\ldots,p_m$ with edges as required by item 1 (resp. item 2) of this Lemma~\ref{l2} exists, since a permutation of $p_1,\ldots,p_m$ to obtain an edge $\xi\eta$ 
in $C_1$ with $\alpha(\xi)=[r-2a+1,r-a]$, $\alpha(\eta)=[r-a+1,r]$ and $\beta(\xi)=\beta(\eta)=[1,r-2a]$ exists (via the notation of display (\ref{ABf})). Then, there is one such edge in each of the cycles $C_i$. 
If $\xi$ is followed by $\eta$ in some $C_i$, then $\alpha(\eta)$ and $\beta(\eta)$ depend only on $\alpha(\xi)$ and $\beta(\xi)$ and not on $\phi_\xi$. 

If $(m-b,a)=(5,2)$, then the same is applied, but a Hamilton path in $K(5,2)$ is taken, not a Hamilton cycle. This means that the selections of $\Phi_i$ and $\Psi_i$ are modified. Specifically, given $\Phi_i$, we choose $\Psi_i$ to be any element of $[1,m]^{(2)}$ with $|\Phi_i\cap \Psi_i|=1$ and $\Psi_i\cap(\beta_i\cup \beta_{i+1})=\emptyset$. Selecting $\Phi_i$ is like previously. So, there is a Hamilton path in $K([1,m])\setminus \beta_i,2)$ from $\Phi_i$ to $\Psi_i$ and we take this as $A^{(i)}$. We can still choose $\Psi_i$ with $\Phi_1\cap(\Psi_s\cup \beta_s\cup \beta_1)=\emptyset$.
\end{proof}

Let $\mathbb{L}_1,\ldots,\mathbb{L}_h,\mathbb{R}_1,\ldots,\mathbb{R}_h$ be pairwise disjoint $k$-sets, where $3<h,k\in\mathbb{Z}$. Let $w_i,x_i\in\mathbb{L}_i$ and $y_i,z_i\in\mathbb{R}_i$, for integers $i$ such that $1\le i\le h$. Consider the graph \begin{eqnarray}\label{Jota}J(k,h)=(V_J,E_J)\;\mbox{ with }\;V_J=(\cup_{i=1}^h (\mathbb{L}_i))\cup(\cup_{i=1}^h (\mathbb{R}_i))\;\mbox{ and }\\E_J=(\cup_{i=1}^h (\{\ell r:\ell\in\mathbb{L}_i,r\in\mathbb{R}_i\}))\cup(\cup_{i=1}^h (\{y_iw_{i+1},z_ix_{i+1}\})),\end{eqnarray} where $w_{h+1}$ and $x_{h+1}$ are identified with $w_1$ and $x_1$, respectively. The vertices $w_i,x_i,y_i$ and $z_i$ are said to be {\it  connectors}.

Notice that $J(k,h)$ is composed by $h$ pairwise disjoint copies of $K_{k,k}$ that form a cycle with two non-adjacent edges that go from the right of each $K_{k,k}$ to the left of the following $K_{k,k}$ in the cycle. Additionally, we denote by $J'(k,h)$ any graph constructed similarly to $J(k,h)$ but allowing the $\mathbb{L}_v$ and $\mathbb{R}_v$  to be either $k$-sets or $(k-1)$-sets so that $J'(k,h)$ contains corresponding copies of $K(k,k-1)$ and $K(k-1,k)$ in equal amounts, (half and half, each).

\begin{lemma}\label{l5}
For all $3<h,k\in\mathbb{Z}$, each graph $J(k,h)$ or $J'(k,h)$ has a Hamilton cycle $H$. Moreover, if $M$ is a matching \cite{BM} of either $J(k,h)$ or $J'(k,h)$ (depending on the case) induced by a set $\mathbb{L}_i\cup\mathbb{R}_i$ with $w_iy_i,x_iz_i\notin M$, ($1\le i\le h$), then $H$ can be selected so that it passes through all of $M$.
\end{lemma} 

\begin{figure}[htp]
\includegraphics[scale=0.61]{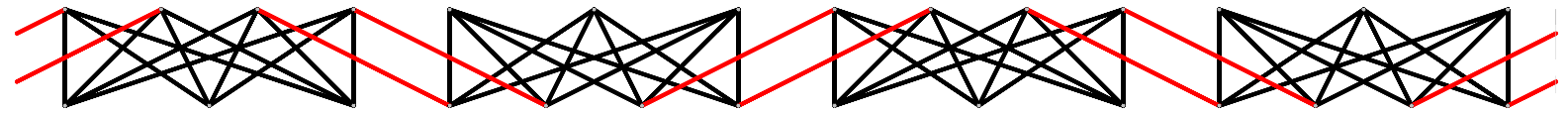}
\caption{Example for Remark~\ref{err2}.}
\label{fig0}
\end{figure}

\begin{figure}[htp]
\hspace*{1.1cm}
\includegraphics[scale=1.0]{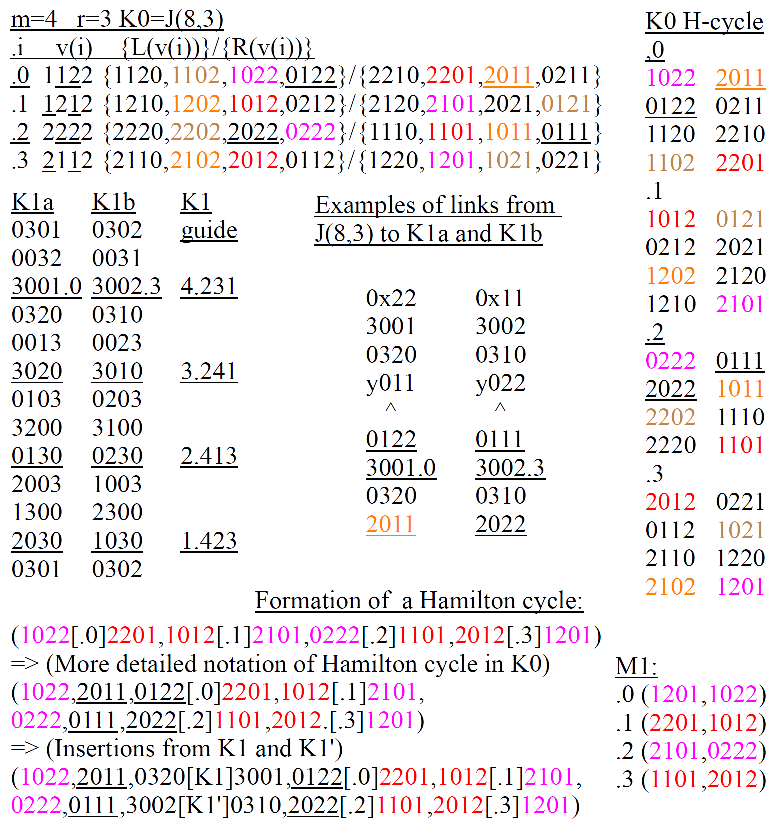}
\caption{Constructing a Hamilton cycle in $K(8,3)$.}
\label{fig1}
\end{figure}

\begin{remark}\label{err2}
Lemma 5 \cite{RJ}, from which Lemma~\ref{l5} arises, assumed $h\ge 2$ and $k\ge 3$, for which the result of \cite{RJ} that claimed the existence of a Hamilton cycle $H$ in $J'(3,2)$ fails for four alternating copies of $K_{3,2}$ and $K_{2,3}$, even if $M$ is empty. In fact, if $e_i$ counts the bridges used from $\mathbb{R}_i$ to $\mathbb{L}_{i+1}$, the cycle degree sums require $e_{i-1}-e_i=2(|\mathbb{L}_i|-|\mathbb{R}_i|)$. The two available bridges per boundary force alternating counts of 0 and 2, leaving two disconnected pairs of such copies. The smallest such example with four alternating copies is a $J'(4,4)$ that happens with $K_{4,3}$ and $K_{3,4}$ as depicted in Figure~\ref{fig0}, where  edges in the copies are black and bridges between contiguous copies are red, with identification of the left and right vertical dotted  lines. In our further examples, the first two appearances of $J'(k,h)$ are in Subsections~\ref{doxi}-\ref{rosy}, where the Hamilton cycles in $K(10,4)$ and $K(12,4)$ are assembled using  $J'(5,8)$ and $J'(6,8)$ shown vertically on the right of Figures\ref{fig3}-\ref{fig4}, vertically. These situations happen in case $r$ even (\ref{duda}) in the proof of Lemma~{l1}.
\end{remark}

\begin{proof} The connector $y_1\in\mathbb{R}_1$ is adjacent to a vertex $w\in\mathbb{L}_2$. Since $M$ is a matching and there are two connectors in $\mathbb{R}_2$, then there is a connector $y\in\mathbb{R}_2$ with $wy\notin M$. There exists a path covering $V(\mathbb{L}_2\cup\mathbb{R}_2)$, starting at $w$, finishing at $y$ and that contains $M$ in either the induced graph $J(h,k)$ or the induced graph $J'(h,k)$. By induction, a path is obtained that ends at a connector $z\in\mathbb{R}_h$ that can be connected to a vertex $x\in\mathbb{L}_1$, so $H$ is finally constructed, using that the edge from $x$ to $y_1$ is not in $M$. 
\end{proof}

Lemma~\ref{l1} will be proved initially for $r\equiv 1\mod 2$ by finding a copy of $J(r+1,2^{r-1})$ in $K_0(n,r)$ and a corresponding matching $M$ under the constrains of Lemma~\ref{l5} that implies the existence of a Hamilton cycle $H$ in $K_0(n,r)$ containing all of $M$. In the process, the sets $\mathbb{L}_i$ and $\mathbb{R}_i$ in display (\ref{Jota}) will be redefined in a  more useful manner in display (\ref{el9}).
Subsequently, the set of remaining vertices of $K_0(n,r)$ must be split into the vertex sets of cycles that can be connected into $H$ by means of edges of $M$. 
If $r\equiv 0\mod 2$, then the procedure to follow to complete the proof is almost the same, but a copy of $J'(r+1,2^{r-1})$ must be used instead.

\begin{proof} {\it (Lemma~\ref{l1})}  To start with, take $r\equiv 1\mod 2$. Let $W$ be the vector collection \begin{eqnarray}W=(v_1,v_2,\ldots,v_m)\end{eqnarray} in $\{0,1,2\}^m$ that satisfy:
{\bf(i)}
$v_1,\ldots,v_r\in\{1,2\}$; {\bf(ii)}
$v_{r+1}=2$; {\bf(iii)}
$v_{r+2}=\cdots =v_m=0$; {\bf(iv)}
$|i:v_i=2|\equiv 0 \mod 2$. 

\begin{figure}[htp]
\hspace*{2.0cm}
\includegraphics[scale=1.3]{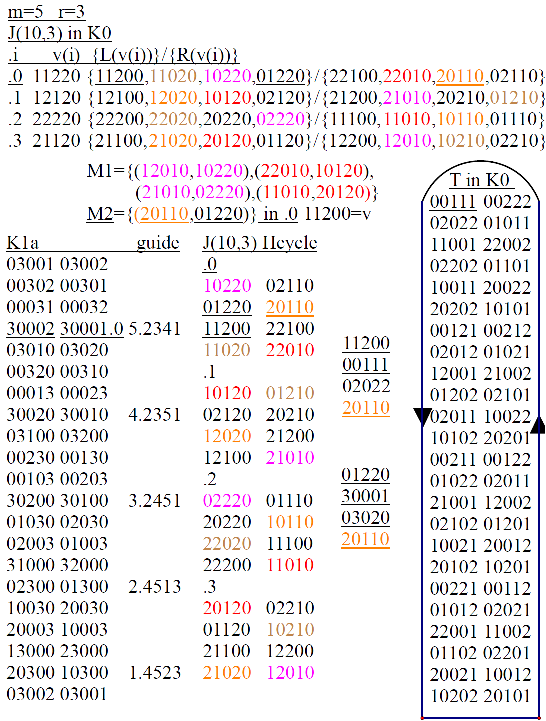}
\caption{Constructing a Hamilton cycle in $K(10,3)$.}
\label{fig2}
\end{figure}

Note that $|W|=2^{r-1}$. For $v\in W$, define 
\begin{eqnarray}\label{el9}\begin{array}{l}\label{v}\mathbb{L}_v=\{\xi\in K_0(n,r)$:$|\{i:1\le i\le r+1,\xi(i)=v_i\}|=r\},\\
\mathbb{R}_v=\{\xi\in K_0(n,r)$:$|\{i:1\le i\le r+1,\xi(i)=\overline{v_i}\}|=r\},
\end{array}\end{eqnarray}

\noindent where $\mathbb{L}_v$ and $\mathbb{R}_v$ stand for the ``left" and ``right" parts of resulting bipartite graphs $K_{r+1,r+1}$. 
The bipartite subgraph $[\mathbb{L}_v,\mathbb{R}_v]$ of $K_0(r,n)$ induced by vertex parts $\mathbb{L}_v$ and $\mathbb{R}_v$ is a copy of $K_{r+1,r+1}$. 
Moreover, $\mathbb{L}_v$ comprehends the sets $\xi$ having: {\bf(a)} a sole 0 among the initial $r+1$ entries; {\bf(b)} $\xi(i)$ agreeing with $v_i$ on the remaining $r$ entries. Also, $\mathbb{R}_v$ comprehends the sets $\xi$ having: {\bf(c)} a sole 0 among the initial $r+1$ entries; {\bf(d)} $\xi_i$ agreeing with $\overline{v_i}$ on the remaining $r$ entries. 

All such copies of $K_{r+1,r+1}$ will be referred to as the {\it $(\mathbb{L},\mathbb{R})$-bricks} of $K_0(n,r)$.

The vectors of $W$ can be ordered cyclically as $v^0,v^1,\ldots,v^{2^{r-1}-1}$ so that consecutive vectors differ in exactly two entries (yielding a Hamilton cycle in a hypercube, or Gray code).  
This ordering can be chosen with first entry unchanged between $v^0$ and $v^1$.  

If $0\le i<2^{r-1}$, then $v^i$ and $v^{i+1}$ (taking $v^{i+1}=v^0$, if $i=2^{r-1} -1$)	
 differ in only two entries, so we can find $w,x\in\mathbb{R}_{v^i}$ and $y,z\in\mathbb{L}_{v^{i+1}}$ with $wy,xz\in E(K_0(n,r))$. It follows that there is a copy of $J(r+1,2^{r-1})$ in $K_0(n,r)$. For each $c\in\{1,2\}^{r-2}$, an edge $\xi\eta$ can be picked up between two corresponding contiguous $(\mathbb{L},\mathbb{R})$-bricks, where $$\begin{array}{c}\xi=(c,0,\frac{3\pm 1}{2},2,0^{m-r-1}),\\\eta=(\overline{c},\frac{3\pm 1}{2},0,1,0^{m-r-1}).\end{array}$$ There is a pair of such edges $\xi\eta$, and exactly one in each pair can be selected to take part of a matching $M_1$, formed exactly by such edges, one per edge pair.

For the case $m=r+1$, the subgraph $J(r+1,2^{r-1})$ is spanning in $K_0(n,r)$. Then Lemma~\ref{l5} yields a Hamilton cycle in such a copy covering $M_1$. 
This meets the constrains of Lemma~\ref{l1}. 

The case $m>r+1$ needs the intervention of $T=[1,m]^{(r)}\setminus[1,r+1]^{(r)}$. We still are assuming $r\equiv 1\mod 2$.
Let us order $T$ into a sequence $B=\beta_1,\ldots,\beta_\ell$ with $A^{(i)}$ empty, ($1\le i\le\ell$). Then, for each $\phi:\beta_1\rightarrow\{1,2\}\subset\mathbb{Z}_4$, $P(B;f;A^{(1)},\ldots,A^{(\ell)})$ is a path in $K_0(n,r)$ containing $\ell$ vertices. There are in all $2^b$ such paths and they cover $T$, its vertices appearing only once each. These paths integrate cycles (as in the proof of Lemma~\ref{l2}), where the last vertex $(\beta_\ell,\emptyset,f)$ connects to the first vertex $(\beta_1,\emptyset,g)$, with $g$ built from $f, \beta_\ell$ and $\beta_1$ similarly as $\phi_{\rho_k}$ is built up from $\phi_{\rho_{k-1}},\beta_{k-1}$ and $\beta_k$ when $P$ assembly was defined after display (\ref{eqn}).

We may assume (by selecting $B$ adequately) that $\beta_1=[3,r+2]$ and $\beta_2=\{2\}\cup[4,r+2]$. Then, each cycle has an edge $(\beta_1,\emptyset,f)(\beta_2,\emptyset,g)$. 

If $f(r+1)=1$, then we select any edge in the $(\mathbb{L},\mathbb{R})$-brick $\mathbb{L}_v\cup\mathbb{R}_v$ with 
\begin{eqnarray}\label{v1}v=(\tfrac{3\pm 1}{2},g(2),\overline{f(3)},\ldots,\overline{f(i)},\ldots,\overline{f(r+1)},0,\ldots,0),\mbox{ where }i\mbox{ runs from }3\mbox{ to }r+1.\end{eqnarray}

If $f(r+1)=2$, then we select any edge in the $(\mathbb{L},\mathbb{R})$-brick $\mathbb{L}_v\cup\mathbb{R}_v$ with 
\begin{eqnarray}\label{v2}v=(\tfrac{3\pm 1}{2},\overline{g(2)},f(3),\ldots,f(i),\ldots,f(r+1),0\ldots,0),\mbox{ where }i\mbox{ runs from }3\mbox{ to }r+1.\end{eqnarray} 
Let the set of edges resulting from this selection be denoted $M_2$, which can be taken so that $M_2\cap M_1=\emptyset$. Then, $M_1\cup M_2$ is a matching and the edges of $M_2$ do not have as an endvertex any connector in the $(\mathbb{L},\mathbb{R})$-bricks induced by the sets $\mathbb{L}_{v}\cup\mathbb{R}_{v}$. According to Lemma~\ref{l5}, there is a Hamilton cycle $H$ of $J(r+1,2^{r-1})$ containing $M_1\cup M_2$. As a consequence, a Hamilton cycle is obtained in $K_0(r,n)$ by connecting into $H$ the cycles that split $T$ by means of the edges of $M_2$. Such a procedure yield the constrains of Lemma~\ref{l1}. 

If on the other side
\begin{eqnarray}\label{duda}r\equiv 0\mod 2,\end{eqnarray} then the same argument holds, except that the $\mathbb{L}_v$ and $\mathbb{R}_v$ now have elements in common, so instead of $J(n,r)$, we have a case of $J'(n,r)$, as defined just before Lemma~\ref{l5} to be mentioned in its statement.  %xxxx 
For example, $\mathbb{L}_{(2,1,1,1,2)}$ and $\mathbb{R}_{(1,2,2,2,2)}$ both contain $(2,1,1,1,0)$. Sections~\ref{doxi} and~\ref{rosy} contain in their respective items 1 other examples of superpositions viewable in their top representations of $J'(10,4)$ in respective Figures~\ref{fig3} and~\ref{fig4}, where repeated copies appear in light-gray color.

\begin{figure}[htp]
\hspace*{1.3cm}
\includegraphics[scale=1.0]{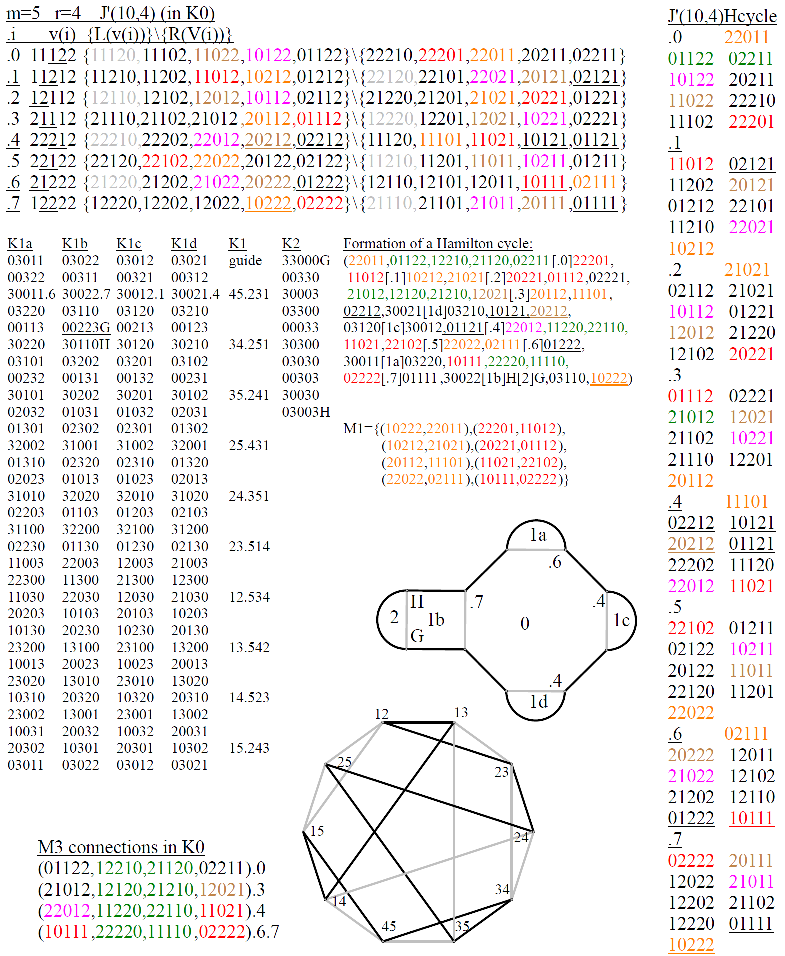}
\caption{Constructing a Hamilton cycle in $K(10,4)$.}
\label{fig3}
\end{figure}

Let the vectors $v\in W$ be disposed as a sequence $(v^0,v^1,\ldots,v^{2^{r-1}-1})$ so that $v^i$ and $v^{i+\frac{2^{r-1}}{2}}$, ($0\le i\le\frac{2^{r-1}}{2}-1$), differ in all their entries (via exchanging $1\leftrightarrow 2$) except for the final entry 2, which remains fixed. Then, one of the repeated copies of sets in the $\mathbb{L}_{v^i}$ and $\mathbb{R}_{v^i}$ can be deleted alternatively along $(v^0,v^1,\ldots,v^{2^{r-1}-1})$ to get the desired Hamilton cycle in $J'(r+1,2^{r-1})$ as a subgraph of $K_0(n,r)$. Those sets that contain connectors are not removed in connecting the $(\mathbb{L},\mathbb{R})$-bricks, for the two entries which vary between the vertices associated with consecutive $(\mathbb{L},\mathbb{R})$-bricks do not have the number $r+1$. In fact, the vertices in 
$$U=\{\xi:\beta(\xi)=[1,r],|\{i:\xi(i)=1\}|=0\mod 2\}$$ are not included, for if $\xi\in U$, then modifying $\xi$ by setting $\xi(r+1)=2$ does not yield a vector in $W$; so, $\xi$ does not belong to any $\mathbb{L}_v$. 
Notice that  $U$ consists of $2^{r-1}$ vertices covering $2^{r-2}$ pairs $(\xi,\eta)$ with $\xi(i)=\overline{\eta(i)}, \forall i\in[1,m]$.

Let $M_3$ be the set of edges $\xi\eta$ in $(\mathbb{L},\mathbb{R})$-bricks that have $\beta(\xi)=\beta(\eta)=[1,r]$, employed in Sections~\ref{doxi}-\ref{rosy} and respective Figures~\ref{fig3}-\ref{fig4} while correcting $[2,r+1]$ $(\ne[1,r])$ in the proof of Lemma 3 \cite{RJ} from which the present proof arises. By the ordering selection of $W$, the edges of $M_3$ are not incident with connectors in the $(\mathbb{L},\mathbb{R})$-brick induced by the sets $\mathbb{L}_{v_i}\cup\mathbb{R}_{v_i}$. The sets $M_1$ and $M_2$ must be reselected to insure that $M_1\cap M_2=\emptyset$, $M_1\cap M_3=\emptyset$ and $M_2\cup M_3=\emptyset$, where $M_1\cup M_2\cup M_3$ is a matching. Lemma~\ref{l5} insures the existence of a Hamilton cycle $H$ covering $M_1\cup M_2\cup M_3$ in $J'(r+1,2^{r-1})$. The vertex pairs in $U$ are then connected to such an $H$ by means of $M_3$. The cycles splitting $T$ must be connected into $H$ via the edges of $M_2$. This gives a Hamilton cycle in $K_0(n,r)$ achieving the conclusion of Lemma~\ref{l1}.  
\end{proof}

\section{Quaternary Hamilton cycle in K(8,3)}\label{exa}

Figure~\ref{fig1} shows how to get a Hamilton cycle in $K(8,3)$ by displaying:

\begin{enumerate}
\item K0 $=K_0(8,3)=J(8,3)$, schematized at the top of Figure,~\ref{fig1} and composed on the upper-left through upper-center of the Figure~\ref{fig1}, with $.i= .0, .1, .2, .3$ presenting the four vectors v(i)$=v^i\in W$ ($i\in\mathbb{Z}_4=\{0,1,2,3\}$) in the proof of Lemma~\ref{l1}, followed by the corresponding parts L(v(i))=$\mathbb{L}_{v^i}$ and R(v(i))=$\mathbb{R}_{v^i}$ of the bipartite graphs $K_{4,4}$ defined in display (\ref{v}),
together with the edges of same-color endvertices (red, orange, rose, hazel) from the red-orange and alternate rose-hazel pairs of 4-tuples in the right parts $\mathbb{R}_v$, of the copies of $K_{4,4}$ to the corresponding red-orange and alternate rose-hazel pairs of 4-tuples in the left parts $\mathbb{L}_{v'}$ of their respective subsequent copies, where the first copy of $K_{4,4}$ is interpreted as following the last copy of $K_{4,4}$.
The red, rose, orange and hazel 4-tuples in these vertex parts represent the vertices $y_i,w_i,z_i,x_i$ of Lemma~\ref{l5}, respectively, so that each edge $y_iw_{i+1}$ or $z_ix_{i+1}$ joining the corresponding $\mathbb{R}_{v^i}$ to the subsequent $\mathbb{L}_{v^{i+1}}$ has its endvertex 4-tuples bearing a common color. Red and rose 4-tuples are set alternatively, allowing to compose Hamilton cycles of K0,  one of which, call it $H$, represented down from the upper-right of Figure~\ref{fig1}, with M1$=M_1$ shown by means of the four edges of the lower-right corner,  namely
$${(1201,1022),(2201,1912),(2101,0222),(1101,2012)}.$$

\item Cycles K1a and K1b in columnwise fashion on the center-left of the figure, with K1$\cup$K1a spanning all vertices of $K_1(8,3)$. As a guide for K1$K_1(8,3)$ formed by K1a and K1b, each three lines of these columnwise  cycles are controlled by an expression $\beta_i.\Phi_iq\Psi_i$ set to the right of the third such line, where $\beta_i$ is a vertex of the graph $G(m,b)=G(4,1)$, with $b=r-2a=3-2.1=1$. $\Phi_i$ and $\Psi_i$ are formed inductively as in items 1--3 in the proof of Lemma~\ref{l2}, and $\Phi_iq\Psi_i$ is the path formed out of the Hamilton cycle $A^{(1)},\ldots,A^{(t)}$ in $K([1,m]\setminus \beta_i,a)=K([1,3]\setminus \beta_i,1)$. The third line of each of K1a and K1b is suffixed with ``.0", ``.3", respectively, indicating that this line and the following one are the endvertices of an edge that forms a 4-cycle (shown in the center of the figure under ``Examples of links from K0 to K1 and K1$'$") with the underscored vertices in a copy of $K_{4,4}$ in K0 also suffixed with ``.0", ``.3", respectively, allowing to form a Hamilton cycle encompassing all vertices of  K0 and K1. The formation of a resulting Hamilton cycle is resumed in the lower-left-center of the figure.
\end{enumerate}

\begin{figure}[htp]
%\hspace*{1.0cm}
\includegraphics[scale=1.3]{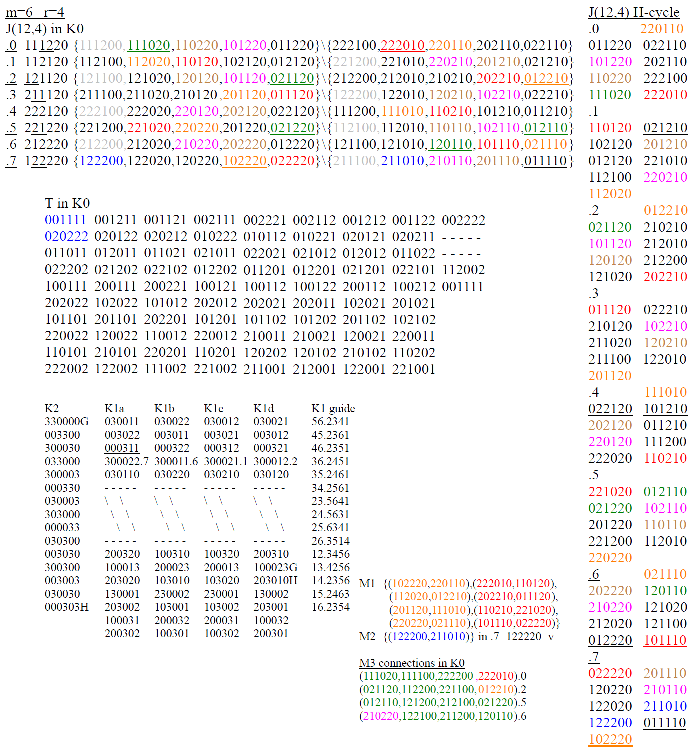}
\caption{Assembling a Hamilton cycle in $K(12,4)$.}
\label{fig4}
\end{figure}

From these two items and Figure~\ref{fig1}, a quaternary Hamilton cycle in $K(8,3)$ is composed as in display (\ref{dis1}).

\begin{eqnarray}\label{dis1}\begin{array}{c}
(1022,2011,0320,0013,3020,0103,3200,0130,2003,1300,2030,0301,0032,3001,\\
0122,2210,1120,0211,1102,2201,1012,2120,1210,2021,1202,0121,0212,2101,\\
0222,0111,3002,0031,0302,1030,2300,1003,0230,3100,0203,3010,0023,0310,\\
2022,1110,2220,1011,2202,1101,2012,1220,2110,1021,2102,0221,0112,1201)
\end{array}\end{eqnarray}

\section{Quaternary Hamilton cycle in K(10,3)}

Figure~\ref{fig2} shows how to get a Hamilton cycle in $K(10,3)$ (see display (\ref{dis2}) by displaying:

\begin{enumerate}
\item $J(10,3)$ in K0 $=K_0(10,3)$, schematized at the top of Figure~\ref{fig2}, with a similar structure to that at the top of Figure~\ref{fig1} but differing from it by suffixing a null entry to each 4-tuple to make it into a 5-tuple.
K0 contains, besides $J(10,3)$, also the graph $T$ with a Hamilton cycle $H''$ shown in two columns on the right of Figure~\ref{fig2} down to the bottom, (leftmost column to be read downwards, then second column to be read upwards, and closing again at 11100).  
With similar notation and colors as in Figure~\ref{fig1}, K0$\setminus T=J(10,3)$ has a Hamilton cycle $H'$ depicted in the center of Figure~\ref{fig2}.  
The matchings M1$=M_1$ and M2$=M_2$ (this related to $T$ via vector $v=11200\in W$ as in display (\ref{v1}))) are also present down from the schematization of $J(10,3)$
in the center of the figure, namely
$$(M_1=\{(12010,10220),(22010,10120),(21010,02220),(11010,20120)\},$$
$$M_2=\{(20110,01220)\}.$$
\item The Hamilton cycle K1a$=H'''$ comprising K1$=K_1(10,3)$ presented vertically in two columns on the left of the figure up to the bottom, with a guide notation $\beta_i.\Phi_iq\Psi_i$ as that of Figure~\ref{fig1}.
\item $H'\cup H''\cup H'''$ forming a Hamilton cycle $H$ of $K(10,3)$ by means of surgery with the two 4-cycles represented vertically on the right of the figure, where involved 5-tuples are underscored.
\end{enumerate}

From these items and Figure~\ref{fig2}, a quaternary Hamilton cycle in $K(10,3)$ is composed as in display (\ref{dis2}).

\begin{eqnarray}\label{dis2}\begin{array}{c}
(01220,30001,00032,00301,03002,20300,13000,20003,10030,02300,31000,02003,\\
01030,30200,00103,00230,03100,30020,00013,00320,03010,30002,00031,00302,\\
03001,10300,23000,10003,20030,01300,32000,01003,02030,30100,00203,00130,\\
03200,30010,00023,00310,03020,20110,02022,11001,02202,10011,20202,00121,\\
02012,12001,01202,02011,10102,00211,01022,21001,02102,10021,20102,00221,\\
01012,22001,01102,20021,10202,20101,10012,02201,11002,02021,00112,10201,\\
20012,01201,12002,02011,00122,20201,10022,02101,21002,01021,00212,10101,\\
20022,01101,22002,01011,00222,00111,11200,22100,11020,22010,10120,01210,\\
02120,20210,12020,21200,12100,21010,02220,01110,20220,10110,22020,11100,\\
22200,11010,20120,02210,01120,10210,21100,12200,21020,12010,10220,02110)\\
\end{array}\end{eqnarray}

\section{Quaternary Hamilton cycle in K(10,4)}\label{doxi}

Figure~\ref{fig3} shows how to get a Hamilton cycle in $K(10,3)$, (see display (\ref{dis3}) by displaying:

\begin{enumerate}
\item $J'(10,4)$ in K0$=K_0(10,4)$ schematized at the top of Figure,~\ref{fig3} and composed by four copies of $K_{4,5}$ and four alternating copies of $K_{5,4}$ together with the edges of same-color endvertices (red, orange, rose, hazel) from the red-orange and rose-hazel pairs of 5-tuples in the right parts $\mathbb{R}_v$ of the copies of $K_{4,5}$ and $K_{5,4}$ to the corresponding red-orange and rose-hazel pairs of 5-tuples in the left parts $\mathbb{L}_{v'}$ of their respective subsequent copies, where the first copy of $K_{4,5}$ is interpreted as following the last copy of $K_{5,4}$. Note that notations and colors are similar to those in Figure~\ref{fig2}, except for the light-gray 5-tuples, which are removed because of their double presence in the display. 
The eight lines $\mathbb{R}_i\cup\mathbb{L}_i$ of $J'(10,4)$ are denoted \underline{.$i$}\,, for $i=0,\ldots,7$.
The matching M1=$M_1$ is shown in the center of the figure, namely
$$\begin{array}{rr}M_1=&\{(10222,22011),(22201,11012),(10212,21021),(20221,01112),\\&(20112,11101),(11021,22102),(22022,02111),(10111,02222)\}.\end{array}$$ 
K0 also includes the matching M3=$M_3$, comprising 
the four copies of $K_2$ presented by the pairs of adjacent vertices $$(11110,22220),(11220,22110),(12120,21210),(12210,21120).$$
In fact, $$\mbox{K0}\setminus M_3=\mbox{K0}\setminus\{11110,22220,11220,22110,12120,21210,12210,21120\}=J'(10,4)$$ has a variety of Hamilton cycles, one of them depicted on the right of the figure. Then, the said four copies of $K_2$ can be inserted between vertices of one such Hamilton cycle, as indicated in the lower-left corner of Figure~\ref{fig3}. This yields a Hamilton cycle of K0.    

\item K1 $=K_1(10,4)$ on the center-left of the figure, as the disjoint union of four vertical 30-cycles K1a, K1b, K1c, K1c, with notation $\beta_i.\Phi_iq\Psi_i$ (as in Figure~\ref{fig1}) indicated to the right of each three affected 5-tuples in the 30 cycles as an auxiliary indication, and the involved graph $G(5,4)$ depicted in the center-bottom of the figure. The underscored 5-tuple pairs (01122,10222) in \underline{.6}, (01111,10222) in \underline{.7} and both (02212,10121) and (20212,011210 in \underline{.4} 
are separated in the Hamilton cycle by inserting the vertices of the said four 30-cycles in the following form:
(01122,30011[K1a]03220,10111) in \underline{.6}, (01111,30022[K1b]03110,10222) in \underline{.7} and both (02212,30021[K1d]03210,10121) and 
(20212,03120[K1c]30012,01121) in \underline{.4}, respectively, allowing the formation of a 200-cycle from K0 and K1. 

\item K2 $=K_2(10,4)$ to the right of K1, as a  vertical 10-path, with endvertices indicated by $G$ and $H$, which are adjacent to the adjacent 5-tuples also indicated $G$ and $H$ in the vertical 30-cycle K1c, allowing the join of the path K2 into K1c, thus forming a larger 42-cycle.
\item The Formation of a Hamilton cycle, according to the information contained in items 1--3,  where [$.i$] indicates the line (.$i$) in K0, for $0\le i\le 7$, and [1a], [1b], [1c] and [1d] stand for the 30-cycles K1a, k1b, K1c and k1d, respectively. A drawing illustrating the Hamilton cycle here is given  below the said Formation and M1.  
 \end{enumerate}

From these items and Figure~\ref{fig3}, a quaternary Hamilton cycle in $K(10,4)$ is composed as in display (\ref{dis3}).

\begin{eqnarray}\label{dis3}\begin{array}{r}
(22011\!,01122\!,12210\!,21120\!,02211\!,10122\!,20211\!,11022\!,22210\!,11102\!,22201\!,11012\!,\\
02121\!,11202\!,20121\!,01212\!,22101\!,11210\!,22021\!,10212\!,21021\!,02112\!,21201\!,10112\!,\\
01221\!,12012\!,21220\!,12102\!,20221\!,01112\!,02221\!,21012\!,12120\!,21210\!,12021\!,21102\!,\\
10221\!,21110\!,12201\!,20112\!,11101\!,02212\!,30021\!,00312\!,03021\!,10302\!,20031\!,13002\!,\\
20310\!,13020\!,20013\!,13200\!,20130\!,10203\!,21030\!,12300\!,21003\!,02130\!,31200\!,02103\!,\\
31020\!,02013\!,01320\!,32001\!,01302\!,02031\!,30102\!,00231\!,03102\!,30210\!,00123\!,03210\!,\\
10121\!,20212\!,03120\!,00213\!,30120\!,03201\!,00132\!,30201\!,01032\!,02301\!,31002\!,02310\!,\\
01023\!,32010\!,01203\!,32100\!,01230\!,12003\!,21300\!,12030\!,20103\!,10230\!,23100\!,10023\!,\\
23010\!,10320\!,23001\!,10032\!,20301\!,03012\!,00321\!,30012\!,01121\!,22202\!,11120\!,22012\!,\\
11220\!,22110\!,11021\!,22102\!,01211\!,02122\!,10211\!,20122\!,11011\!,22120\!,11201\!,22022\!,\\
02111\!,20222\!,12011\!,21022\!,12102\!,21202\!,12110\!,01222\!,30011\!,00322\!,03011\!,20302\!,\\
10031\!,23002\!,10310\!,23020\!,10013\!,23200\!,10130\!,20203\!,11030\!,22300\!,11003,02230\!,\\
31100\!,02203\!,31010\!,02023\!,01310\!,32002\!,01301\!,02032\!,30101\!,00232\!,03101\!,30220\!,\\
00113\!,03220\!,10111\!,22220\!,11110\!,02222\!,20111\!,12022\!,21011\!,12202\!,21102\!,12220\!,\\
01111\!,30022\!,00311\!,03022\!,10301\!,20032\!,13001\!,20320\!,13010\!,20023\!,13100\!,20230\!,\\
10103\!,22030\!,11300\!,22003\!,01130\!,32200\!,01103\!,32020\!,01013\!,02320\!,31001\!,02302\!,\\
01031\!,30202\!,00131\!,03202\!,30110\!,03003\!,30030\!,00303\!,03030\!,30300\!,00033\!,03300\!,\\
30003\!,00330\!,33000\!,00223\!,03110\!,10222)
\end{array}\end{eqnarray}

\section{Quaternary Hamilton cycle in K(12,4)}\label{rosy}

Figure~\ref{fig4} shows how to get a Hamilton cycle in $K(12,4)$ by displaying:
\begin{enumerate}
\item $J'(12,4)$ in K0$=K_0(12,4)$, schematized at the top-left-and-center of Figure~\ref{fig4}, differing from Figure~\ref{fig3} by suffixing a null entry to each 5-tuple in order to make it into a 6-tuple. A Hamilton cycle $H'$ of $J'(12,4)$ is schematized on the right of the figure in a similar fashion to that of Figure~\ref{fig4}. 
 The matching M1=$M_1$ is
 $$\begin{array}{rr}
 M_1=&\{(102220,220110),(222010,110120),(112020,012210),(202210,011120),\\
 &(201120,111010),(110210,221020),(220220,021110),(101110,022220)\}.
 \end{array}$$
The matching M2=$M_2$ is
 \begin{eqnarray}M_2=\{(122200,211010)\},\end{eqnarray}
for the sole vector $v=122220$ in the set $W$ according to display (\ref{v1}) and corresponding to the subgraph $T$ of K0
 in item 2 below, with a variety of Hamilton cycles, one of them, call it $H''$, described in item 2 below.
 The matching M3=$M_3$ is given by the four copies of $K_2$ spanned by the eight vertices in $$\{111100,222200,112200,221100,121200,\\212100,122100,211200\}$$.
 This matching $M_3$ can be inserted in $H'$ as indicated in display (\ref{M3}).
\begin{eqnarray}\label{M3}\begin{array}{rr}
(111020,111100,222200,222010).0&(021120,112200,221100,012210).2\\
(012110,121200,212100,021220).5&(210220,122100,211200,120110).6
\end{array}\end{eqnarray}
where the suffix indicates the row number in the presentation of $J'(12,4)$ in Figure~\ref{fig4}. 

\item The subgraph $T$ in K0, presented in the middle to the left in Figure~\ref{fig4} as a Hamilton160-cycle $H''$ encompassing 16 contiguous columns of which the first eight are shown, and where the remaining eight are obtained by complementation 1$\leftrightarrow$2 from those first eight.
 The first two 6-tuples of $H''$, in blue color, allow the formation of a 4-cycle with the two 6-tuples also in blue color in the copy $\underline{.7} $ of $K_{5,5}$ in $J'(12,4)$, allowing the formation of a Hamilton cycle of K0$\setminus V(M_3)=J'(12,4)\cup T$.

\item A 15-cycle in K2 $=K_2(12,4)$ and four 60-paths K1a, K1b, K1c and K1d of 6-tuples forming four corresponding 60-cycles in K1=$K_1(12,4)$ (shortened vertically by hinting just some initial and terminal 6-tuples) are represented in the lower-left of Figure~\ref{fig4}, with a further right column guide having the corresponding auxiliary notations $\beta_i.\Phi_iq\Psi_i$, ($0\le i\le 14$). The pairs  of 6-tuple with letters G and H on their right sides form a 4-cycle that allows a 75-cycle encompassing K2 and K1d; then, the underscored 6-tuples ending in $\underline{.7}$  and $\underline{.1}$ both in K0 and K1, allow a 335-cycle encompassing K2, K1 and the Hamilton cycle of K0 encompassing the cycles $H',H''$ (or K0$\setminus V(M_3)=J'(12,4)\cup T$) and the insertions of $M_3$ listed in display (\ref{M3}).
\end{enumerate}

The Hamilton cycle $H'$ of $J,(12,4)$ schematized on the right of Figure~\ref{fig4} is shown in display (\ref{124}), where tuple pairs in Italics and doubly underlined-overlined tuple pairs indicate connections to corresponding tuples with $M_3$ in display (\ref{M3}). The Hamilton cycle $H''$ of $T$ is shown in display (\ref{T}), where simply underlined-overlined tuple pairs indicate connections to corresponding tuple pairs in displays (\ref{k1})-(\ref{k2})-(\ref{k3})-(\ref{k4}) corresponding to the 60-cycles K1a, K1b, K1c, K1d. This last mentioned 60-cycle admits connection with K2 in those tuples suffixed with the letters G and H, where K2 has its Hamilton path presented in display (\ref{GH}).

\begin{eqnarray}\label{124}\begin{array}{r}
(220110,011220,022110,101220,202110,110220,222100,{\it 111020},{\it 222010},\\
110120,\underline{021210},\overline{102120},201210,012120,221010,112100,220210,112020,\\
{\it 012210},{\it 021120},210210,101120,212010,120120,212200,121020,202210,\\
011120,022210,210120,102210,211020,120210,211100,122010,201120,\\
111010,022120,101210,202120,011210,220120,111200,222020,110210,\\
221020,{\it 012110},{\it 021220},102110,201220,110110,221200,112010,220220,\\
021110,202220,{\it 120110},{\it 210220},121020,212020,121100,\underline{012220},\overline{101110},\\
\underline{022220},\overline{201110},120220,210110,122020, \underline{\underline{211010}},
\underline{\underline{122200}},\overline{\it {011110}},{\it 102220})
\end{array}\end{eqnarray}

\begin{eqnarray}\label{T}\begin{array}{r}
(\underline{\underline{001111}},
\underline{\underline{020222}},
011011,
022202,
100111,
202022,
101101,
220022,
110101,
222002,\\
001211,
020122,
012011,
021202,
200111,
102022,
201101,
120022,
210101,
122002,\\
001121,
020212,
011021,
022102,
200221,
101012,
202201,
110012,
220201,
111002,\\
002111,
010222,
021011,
012202,
100121,
202012,
002221,
010112,
022021,
011201,\\
100112,
202021,
101102,
210011,
120202,
211001,
101201,
220012,
110201,
221002,\\
002112,
010221,
021012,
012201,
100122,
202011,
101202,
210021,
120102,
212001,\\
 001212,
020121,
012012,
021201,
200112,
102021,
201102,
001122,
020211,
011022,\\
022101,
100212,
201021,
102102,
220011,
110202,
221001,
120021,
210102,
122001,\\

002222,
010111,
022022,
011101,
200222,
101011,
202202,
110011,
220202,
111001,\\
002122,
010211,
021022,
012101,
100222,
201011,
102202,
210011,
120202,
211001,\\
002212,
010121,
022012,
011201,
100112,
202021,
101102,
220021,
110102,
222001,\\
001222,
020111,
012022,
021101,
200212,
101021,
001112,
020221,
011012,
022102,\\
200221,
101012,
202201,
120022,
210101,
122002,
202102,
110021,
220102,
112001,\\
001221,
020112,
012021,
021102,
200211,
101022,
202101,
120012,
210201,
121002,\\
 002121,
010212,
021021,
012102,
100221,
201012,
102201,
002211,
010122,
022011,\\
011202,
200121,
102012,
201201,
110022,
220101,
112002,
210012,
120201,
211002)\\
\end{array}
\end{eqnarray}

\begin{eqnarray}\label{k1}\begin{array}{r}
(030011,
003022,
\underline{000311},
\overline{300022},
030110,
003220,
000113,
300220,\\
030101,
003202,
000131,
300202,
031001,
002302,
001031,
302002,\\
031010,
002320,
001013,
302020,
031100,
002230,
001103,
302200,\\
011030,
022003,
011300,
322000,
010130,
020203,
013100,
320200,\\
010013,
023020,
010310,
320020,
013001,
020032,
310001,
020302,\\
113000,
220300,
110030,
220003,
101300,
232000,
101030,
202003,\\
130100,
203200,
100130,
200203,
130010,
200320,
100013,
203020,\\
130001,
203002,
100031,
200302)\\
\end{array}\end{eqnarray}

\begin{eqnarray}\label{k2}\begin{array}{r}
(030022,
003011,
000322,
\underline{300011},
\overline{030220},
003110,
000223,
300110,\\
030202,
003101,
000232,
300101,
032002,
001301,
002032,
301001,\\
032020,
001310,
002023,
301010,
032200,
001130,
002203,
301100,\\
022030,
011003,
022300,
311000,
020230,
010106,
023200,
310100,\\
020023,
013010,
020320,
310010,
023002,
010031,
320002,
010301,\\
223000,
110300,
220030,
110003,
202300,
131000,
202030,
101003,\\
230200,
103100,
200230,
100103,
230020,
100310,
200023,
103010,\\
230002,
103001,
200032,
100310)\\
\end{array}\end{eqnarray}

\begin{eqnarray}\label{k3}\begin{array}{c}
(030012,
003021,
000312,
\underline{300021},
\overline{030210},
003120,
000213,
300120,\\
030201,
003102,
000231,
300102,
032001,
001302,
002031,
301002,\\
032010,
001320,
002013,
301020,
032100,
001230,
002103,
301200,\\
012030,
021003,
012300,
321000,
010230,
020103,
013200,
320100,\\
010023,
023010,
010320,
320010,
013002,
020031,
310002,
020301,\\
213000,
120300,
210030,
120003,
201300,
132000,
201030,
102003,\\
230100,
103200,
200130,
100203,
230010,
100320,
200013,
103020,\\
230001,
103002,
200031,
100302)\\
\end{array}\end{eqnarray}

\begin{eqnarray}\label{k4}\begin{array}{r}
(030021,
003012,
000321,
\underline{300012},
\overline{030120},
003210,
000123,
300210,\\
030102,
003201,
000132,
300201,
031002,
002301,
001032,
302001,\\
031020,
002310,
001023,
302010,
031200,
002130,
001203,
302100,\\
021030,
012003,
021300,
312000,
020130,
010206,
023100,
310200,\\
020013,
013020,
020310,
310020,
023001,
010032,
320001,
010302,\\
123000,
210300,
120030,
210003,
102300,
231000,
102030,
201003,\\
130200,
203100,
100230,
200103,
130020,
200310,
100023,
203010,\\
130002,
203001,
100032,
200310)
\end{array}\end{eqnarray}

\begin{eqnarray}\label{GH}\begin{array}{r}
(330000G,
003300,
300030,
300003,
033000,
000330,
030003,
303000,\\
000033,
030300,
003030,
300300,
003003,
030030,
000303H)
\end{array}\end{eqnarray}

\section{Quaternary Hamilton cycle in K(12,5)}\label{ejemplo5}

\begin{figure}[htp]
\hspace*{1.7cm}
\includegraphics[scale=1.85]{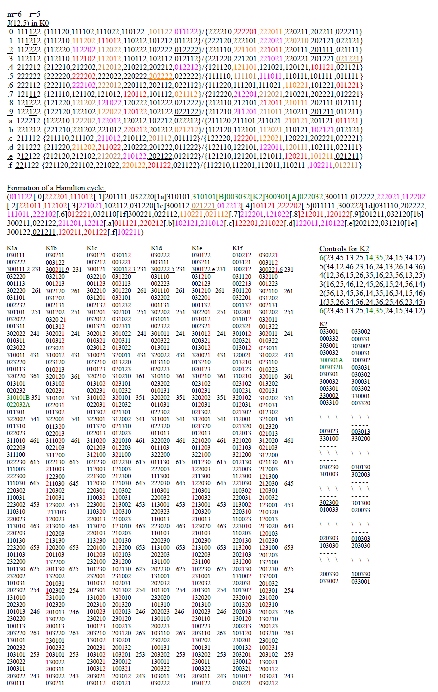}
\caption{Assembling a Hamilton cycle in $K(12,5)$.}
\label{fig5}
\end{figure}

Figure~\ref{fig5} shows how to get a Hamilton cycle in $K(12,5)$ by displaying:
\begin{enumerate}
\item $J(12,5)$ in K0 $=K_0(12,5)$, schematized at the top of the figure, composed by 16 copies of $K_{6,6}$ plus the edges of same-color endvertices from the red-orange and rose-hazel pairs of 6-tuples in the right parts of the bipartite subgraphs $K_{6,6}$ to the corresponding red-orange and rose-hazel pairs of  6-tuples in the respective subsequent bipartite subgraphs $K_{6,6}$, where the first copy of $K_{6,6}$ follows the last copy of $K_{6,6}$. 
The 16 copies of the bipartite subgraphs $K_{6,6}$ have headers successively numbered $.0,.1,\ldots,9,.a,\ldots,.f$. Immediately down from $J(12,5)$, the formation of a Hamilton cycle of $K(12,5)$ is shown, formed from the information provided in the totality of the figure and the following clarifying items 2 and 3.

\item Then, K1 $=K_1(12,5)$ is developed down to the bottom of the figure and formed by the disjoint union of six cycles, namely the 60-cycles K1a, K1b, K1d, K1e (shown vertically) and the two 120-cycles K1c, K1f (each one shown in two subsequent columns), where each cycle is accompanied on its right by the corresponding auxiliary notations $\Phi_iq\Psi_i$ (shortened from $\beta_i.\Phi_iq\Psi_i$, where the $\beta_i$ arose in Example~\ref{arose}) for each three previous 6-tuples. The underscored 6-tuples in the third rows of each such cycle are followed by the underscored notation $\underline{.i}$ indicating  that the third and fourth rows are 6-tuples adjacent to corresponding underscored 6-tuples in the copies of $K_{6,6}$ headed exactly by the underscored $\underline{.i}$. Note the sole red entry in each 6-tuple in K1b, K1c, K1e and K1f, indicating the sole entry from $\{1,2\}$ in each such 6-tuple different from the other three such entries, where there is a forced selection of such a red entry down each column.  

\item K2 $=K_2(12,5)$, presented in two (summarized) columns to the right of K1, and preceded on top by its {\it auxiliary control} that must be applied sequentially twice (once per column) in order to yield all of K2 as a 120-cycle. The auxiliary control is vertically formed by six expressions $\beta_i(\Phi_i,q,\Psi_i)=\beta_i(\Phi_i,\ldots,\Psi_i)$, where $\Phi_iq\Psi_i$ stands for a string of ten integer pairs, for $i=0,1,2,3,4,5$, with (0,1,2,3,4,5) as a Hamilton cycle of positions in $G(6,5)$. For example the starting auxiliary control 6(23,$\ldots$ forms the initial 6-tuple 033001 of the first vertically shown cycle (headed by K2), with entry 3 occupying position 2 and 3 and entry 1 (from alternating entries in $\{1,2\}$) occupying position 6. Moreover, the fifth and sixth lines of K2 in green and followed by symbols A and B form a 4-cycle with the two green 6-tuples in the 60-cycle K1a (also followed by A and B), allowing a larger 180-cycle encompassing K1a and the 120-cycle K2 formed by the already mentioned first vertically shown cycle followed to its right by a second vertically shown cycle.  
\end{enumerate}

\section{Quaternary Hamilton cycle in K(14,6)}\label{ejemplo6}

\begin{figure}[htp]
\hspace*{1.2cm}
\includegraphics[scale=1.6]{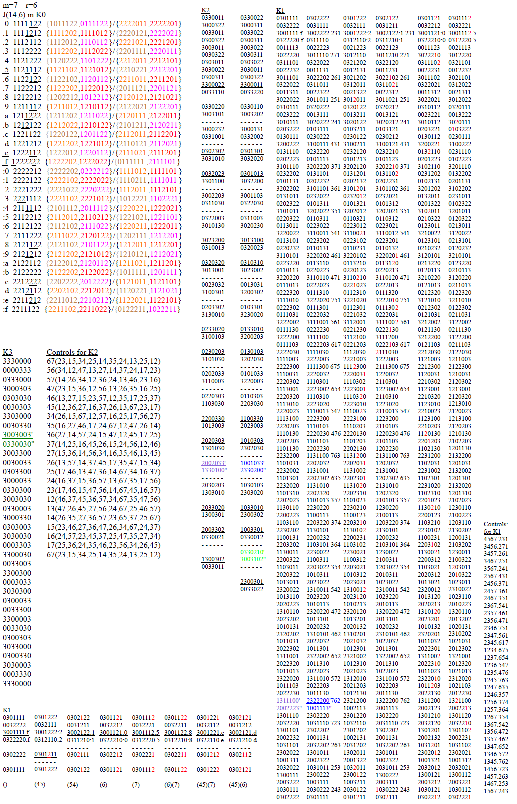}
\caption{Assembling a Hamilton cycle in $K(14,6)$.}
\label{fig6}
\end{figure}

Figure~\ref{fig6} shows how to get a Hamilton cycle in $K(14,6)$ by displaying:
\begin{enumerate}
\item $J(14,6)$ in K0 $=K_0(14,6)$, schematized at the upper-left of the figure, composed by 16 copies of $K_{6,7}$ and 16 alternating copies of $K_{7,6}$ (by an argument as in Figures~\ref{fig3}-\ref{fig4}, but comprised, here displaying just colored 7-tuples; the reader may complete details, noting that initial light-gray braces indicate 6-vertex parts of copies of either $K_{6,7}$ or $K_{7,6}$ in contrast to 7-vertex parts) plus the edges of same-color endvertices from the red-orange and rose-hazel pairs of 7-tuples in the right parts of the bipartite graphs to the corresponding red-orange and rose-hazel pairs of  7-tuples in the respective subsequent bipartite graphs, 
where the first $K_{6,7}$ follows the last $K_{7,6}$. 
The 32 bipartite graphs have headers successively numbered $.0,.1,\ldots,9,.a,\ldots,.f$ and then $:0,:1,\ldots,9,:a,\ldots,:f$.

\item K1 $=K_1(14,6)$ is the union of sixteen 105-paths, of which six are shown on the right side of the figure with auxiliary control shown on the right of the first two 105-paths, that form a 210-cycle, and in the middle of the next four 105-paths, that are the first half of corresponding 210-cycles, (Note the red entries in these four paths, starting and ending the vertical columns of the sole different entries of $\{1,2\}$ in each 7-tuple). The resulting five 210-cycles and three remaining  210-cycles are sketched on the lower-left of the figure. Auxiliary control for the 16 intervening 105-paths are shown on the lower right of the figure in a style following the one of previous figures. 
The disjoint union of the resulting eight 210-cycles forms K1. Their join into K0 is indicated by pairs of contiguous 7-tuples of which the top one is underlined, with both 7-tuples followed by the heading, either ``.$i$" or ``:$i"$", of the corresponding line (brick) of K0.  

\item K2 $=K_2(14,6)$, between K0 and K1 in the figure, with the auxiliary controls for K2 displayed below K0 (and to the right of K3), forming two 420-cycles, one per each of the two columns (combining each: two passes of the auxiliary controls -- associated to the vertically shown Hamilton cycle (67,56,\ldots,16,17) of $G(7,6)$ -- starting at 0330011 and 0330021 on the left column and at 0330022 and 0330012 on the right column.
The first ten rows of each of the two columns of K2, controlled by the first auxiliary control 67(23,\ldots,12), end at a underscored 7-tuple, and most of the rest of those columns are  formed by 20 sections of ten 7-tuples of which only the first and the underscored last 7-tuples are shown separated by a row of ellipses representing the remaining eight 7-tuples. The two columns forming K2 have this partially detailed account of the 210-paths that starts at 0330011 and 0330022, and the remaining 210-path just have mentioned their initial 7-tuples 0330021 and 033012, then rows of ellipses, then the initial vertices again, closing each a 420-cycle. The violet and blue pairs of 7-tuples here and the respective violet and blue pairs in K1 allow to connect both 420-cycles of K2 into K1.

\item K3 $=K_3(14,6)$ is a Hamilton cycle obtained by replacing ones by threes in the Hamilton cycle of $K(7,3)$ obtained by permuting columns 2 and 4 in the Hamilton cycle in \cite[Figure 5]{odd}. The green pair of 7-tuples here and the green pair of 7-tuples in K2 allow to connect K3 to K2.
\end{enumerate}

{\bf Acknowledgement:} The author is thankful to the reviewer for his indications leading to a counterexample in Example~\ref{missing} and corrections in Remark~\ref{duda} and matching $M_3$.%, first taken as appearing in reference~\cite{RJ}.

\end{document}